\documentclass[a4paper,reqno]{amsart} 

\usepackage{amssymb}
\usepackage[mathcal]{euscript} 

\usepackage{hyperref}

\usepackage{bbm}

\newcommand{\bydef}{:=}

\newcommand{\id}{\mathrm{id}}

\newcommand{\cC}{\mathcal{C}}

\newcommand{\cI}{\mathcal{I}}
 
\newcommand{\cK}{\mathcal{K}}

\newcommand{\cQ}{\mathcal{Q}} 

\newcommand{\cS}{\mathcal{S}} 

\newcommand{\cU}{\mathcal{U}} 
\newcommand{\cV}{\mathcal{V}}

\DeclareMathOperator{\CD}{\mathfrak{CD}}
\DeclareMathOperator{\Cay}{\mathfrak{Cay}}

\newcommand{\RR}{\mathbb{R}} 
\newcommand{\CC}{\mathbb{C}}
\newcommand{\HH}{\mathbb{H}} 
\newcommand{\OO}{\mathbb{O}}
\newcommand{\FF}{\mathbb{F}}

\DeclareMathOperator{\im}{\mathrm{im}\,}
\DeclareMathOperator{\Aut}{\mathrm{Aut}}

\DeclareMathOperator{\Mat}{\mathrm{Mat}}

\DeclareMathOperator{\Fix}{\mathrm{Fix}}

\newenvironment{romanenumerate} 
{\begin{enumerate}

}{\end{enumerate}}

\newcommand{\cX}{\mathcal{X}}

\newcommand{\qup}{\textup{q}}
\newcommand{\bqup}{\textup{b}_{\textup{q}}}

\newtheorem{theorem}{Theorem}[section]
\newtheorem{proposition}[theorem]{Proposition}
\newtheorem{lemma}[theorem]{Lemma}
\newtheorem{corollary}[theorem]{Corollary}

\theoremstyle{definition} 
\newtheorem{definition}[theorem]{Definition}
\newtheorem{example}[theorem]{Example}

\theoremstyle{remark} \newtheorem{remark}[theorem]{Remark}
\numberwithin{equation}{section}

\def\hregleta{\hrule height .5pt}
\def\hreglon{\hrule height 1pt}
\def\vreglon{\vrule height 12pt width1pt depth 4pt}
\def\vregleta{\vrule width .5pt}
\def\hreglonfill{\leaders\hreglon\hfill}

\def\hregletafill{\leaders\hregleta\hfill}

\begin{document}

\title[Order $2$ automorphisms of Cayley algebras]%
{Order $2$ automorphisms of Cayley algebras and the nonorthogonal Cayley-Dickson doubling
process}

\author[A.~Elduque]{Alberto Elduque} 
\address{Departamento de
Matem\'{a}ticas e Instituto Universitario de Matem\'aticas y
Aplicaciones, Universidad de Zaragoza, 50009 Zaragoza, Spain}
\email{elduque@unizar.es} 
\thanks{Supported by grant PID2025-167827NB-C31 funded by
MICIU/AEI/10.13039/501100011033 and by grant 
E22\_26R (Gobierno de Arag\'on).}




\begin{abstract}
Over fields of characteristic not $2$, the subalgebra of fixed elements by any order $2$ automorphism of a
Cayley algebra is a quaternion algebra, that is, a twisted form of the algebra of $2\times 2$-matrices
over the ground field, and conversely, any quaternion subalgebra of a Cayley algebra is the subalgebra of elements
fixed by an order $2$ automorphism.

The situation over fields of characteristic $2$ is completely different. 
It is shown that the subalgebra of fixed elements by any order
$2$ automorphism of a Cayley algebra is either a maximal subalgebra of dimension $6$, and this
can happen only if the Cayley algebra is split, or a twisted form of the group algebra of Klein's $4$-group, and
 conversely, any subalgebra of a Cayley algebra which is such a twisted form is the subalgebra of elements
fixed by an order $2$ automorphism. These subalgebras are the natural setting for the nonorthogonal
Cayley-Dickson doubling process, considered by Garibaldi and Petersson for purely inseparable field extensions
of exponent at most $1$.

The conjugacy classes of order $2$ automorphisms of any Cayley algebra are described in this terms.
\end{abstract}

\maketitle


\bigskip

\begin{center}
\textit{Dedicated to professor Ivan Shestakov, on the occasion of his 80th birthday}
\end{center}

\bigskip

\section{Introduction}\label{se:intro}

Let $\FF$ be an arbitrary ground field. A \emph{composition algebra} over $\FF$ is a nonassociative (i.e., not
necessarily associative) algebra $\cC$ over $\FF$ (in other words, a vector space with a bilinear map
$\cC\times \cC\rightarrow \cC$, $(x,y)\mapsto xy$), endowed with a regular quadratic form $\qup\colon \cC\rightarrow \FF$,
called the \emph{norm}, which is multiplicative: 
\begin{equation}\label{eq:qxy}
\qup(xy)=\qup(x)\qup(y)
\end{equation}
 for all $x,y\in \cC$.
The form $\qup$ being regular means that either the associated polar form, 
given by $\bqup(x,y)=\qup(x+y)-\qup(x)-\qup(y)$, is nondegenerate, or the characteristic of $\FF$ is $2$ and the 
radical of $\bqup$ is one-dimensional and not annihilated by $\qup$.

In case $\cC$ is unital, $\cC$ is said to be a \emph{unital composition algebra} or a \emph{Hurwitz algebra}.
In this case $\qup(1)=1$. The basic facts on Hurwitz algebras can be consulted in \cite[Chapter VIII]{KMRT},
\cite[Chapter 2]{ZSSS}, or \cite{Eld20}). We review some of their features.

By linearization of \eqref{eq:qxy} we obtain:
\begin{equation}\label{eq:qxy_linear}
\begin{gathered}
\bqup(x y,x z)=\qup(x)\bqup(y,z),\\
\bqup(x y,t z)+\bqup(t y,x  z)=\bqup(x,t)\bqup(y,z),
\end{gathered}
\end{equation}
for any $x,y,z,t\in\cC$.
With $t=1$ or $z=1$, the last equation gives
\begin{equation}\label{eq:q_adjoints}
\bqup(xy,z)=\bqup(y,\overline{x}z)=\bqup(x,z\overline{y})
\end{equation}
for any $x,y,z$ in a Hurwitz algebra, where the map $x\mapsto \overline{x}=\bqup(x,1)1-x$ is an involution (the
canonical involution).

Any element $x$ in a Hurwitz algebra $\cC$ satisfies the Cayley-Hamilton equation:
\begin{equation}\label{eq:CayleyHamilton}
x^2-\bqup(x,1)x+\qup(x)1=0
\end{equation}
which can be written as
\begin{equation}\label{eq:xxbar}
x\overline{x}=\overline{x}x=\qup(x)1.
\end{equation}
Equation \eqref{eq:qxy_linear} can also be used to prove a strengthening of \eqref{eq:xxbar}, namely
\begin{equation}\label{eq:yxxbar}
\overline{x}(xy)=\qup(x)y=(yx)\overline{x}
\end{equation}
for all $x,y\in\cC$.

The celebrated Hurwitz Theorem  asserts that the dimension of a Hurwitz algebra is restricted to 
$1$, $2$, $4$, or $8$. These algebras are the analogues, over arbitrary fields, of the real division algebras of
the real numbers $\RR$, complex numbers $\CC$, quaternions $\HH$ and octonions $\OO$ (see, e.g., \cite{Eld20}). 

The two-dimensional Hurwitz algebras are the commutative separable algebras of dimension $2$ over $\FF$, that
is, they are either a degree $2$ separable field extension of $\FF$ or isomorphic to $\FF\times\FF$ (the split
case). 
The four-dimensional Hurwitz algebras are the quaternion algebras over $\FF$, that is, the twisted forms
of the algebra $\Mat_2(\FF)$ of $2\times 2$ matrices. The eight-dimensional Hurwitz algebras are called
\emph{Cayley algebras}. They are obtained by doubling quaternion algebras.

Actually, if $\cQ$ is a proper unital subalgebra of $\cC$ such that the restriction of $\bqup$ to $\cQ$ is
 nondegenerate,  $\cC$ contains also a subalgebra obtained by `doubling' $\cQ$, in a way similar to the construction of $\HH$ from two copies of $\CC$, or the construction of $\OO$ from two copies of $\HH$.

By nondegeneracy of $\bqup$, $\cC=\cQ\oplus \cQ^\perp$, and we may pick $u\in \cQ^\perp$ with 
$\qup(u)\neq 0$. Let $\alpha=-\qup(u)$. As $1\in\cQ$, $\bqup(u,1)=0$ and hence $\overline{u}=-u$ and $u^2=\alpha 1$ by the Cayley-Hamilton equation. Then the subspaces $\cQ$ and $\cQ u$ are orthogonal 
(i.e., $\cQ u\subseteq \cQ^\perp$), and the following properties hold for any $x,y\in \cQ$:
\[
x u=u\overline{x},\quad
x (y u)=(y x) u,\quad
(y u)x=(y\overline{x}) u,\quad
(x u)(y u)=\alpha\overline{y} x.
\]
Therefore, the subspace $\cQ\oplus\cQ u$ is also a subalgebra, and the restriction of $\bqup$ 
to it is nondegenerate. The multiplication and norm are given by:
\begin{equation}\label{eq:CD}
\begin{gathered}
(a+bu)(c+d u)=
 (a c+\alpha\overline{d} b)+(d a+b\overline{c}) u,\\
\qup(a+b u)=\qup(a)-\alpha\qup(b),
\end{gathered}
\end{equation}
for any $a,b,c,d\in\cQ$.

Moreover, given a Hurwitz algebra $\cQ$ with nondegenerate $\bqup$, and a nonzero scalar $\alpha\in\FF$, consider the direct sum of two copies of $\cQ$: $\cC=\cQ\oplus\cQ u$, with multiplication and norm given by \eqref{eq:CD}, extending those on $\cQ$. Then $\cC$ is again a Hurwitz algebra if and only if
$\cQ$ is associative (see, e.g. \cite[\S 1.2.1]{Eld20}). In this situation we write $\cC=\CD(\cQ,\alpha)$ and say
that $\cC$ is obtained by the \emph{Cayley-Dickson doubling process} from $\cQ$.
If the characteristic of $\FF$ is not $2$, any Hurwitz algebra of dimension $>1$ is obtained by 
iterating the Cayley-Dickson doubling
process at most three times from $\FF$, while if the characteristic of $\FF$ is $2$, any Hurwitz algebra of dimension
$>2$ is obtained by iterating the Cayley-Dickson doubling process at most twice from a separable commutative
algebra of dimension $2$. Up to dimension $2$ these algebras are associative and commutative, in dimension
$4$ the algebras are associative, these are the quaternion algebras, but Cayley algebras are no longer associative,
although they are alternative, that is, they satisfy the following weak associative laws: $x(xy)=x^2y$, $(yx)x=yx^2$,
for all $x,y$, which follow from \eqref{eq:yxxbar}.

\smallskip

If the norm of a Hurwitz algebra does not represent $0$, then all nonzero elements are invertible and the
algebra is a division algebra. On the other hand, Hurwitz algebras with isotropic norm are unique, 
up to isomorphism, in each possible dimension: $2$, $4$, and $8$.

Actually, if $a$ is an element of a Hurwitz algebra $\cC$ with trivial norm: $\qup(a)=0$ (and this always exist if
$\dim_\FF\cC\geq 2$ and $\FF$ is algebraically closed), take $b\in\cC$ such that $\bqup(a,\overline{b})=1$, 
so that $\bqup(a b,1)=1$, because of \eqref{eq:q_adjoints}. Also $\qup(a b)=\qup(a)\qup(b)=0$. By the 
Cayley-Hamilton equation \eqref{eq:CayleyHamilton}, the nonzero element $e_1\bydef a b$ satisfies 
$e_1^{2}=e_1$, that is, $e_1$ is an idempotent. Consider too the idempotent  
$e_2\bydef 1-e_1=\overline{e_1}$, and the subalgebra $\cK=\FF e_1\oplus \FF e_2\,(\cong\FF\times\FF)$.  

For any $x\in\cK^\perp$, $x e_1+\overline{x e_1}=\bqup(x e_1,1)=\bqup(x,\overline{e_1})=\bqup(x,e_2)=0$ 
and, as $\overline{x}=-x$ and $\overline{e_1}=e_2$, we conclude that $x e_1=e_2 x$, and in the same way, 
$x e_2=e_1 x$, for any $x\in\cK^\perp$.

But $x=1 x=e_1 x+e_2 x$, and $e_2 (e_1 x)=(1-e_1) (e_1 x)=0=e_1 (e_2 x)$. 
It follows that $\cK^\perp$ splits as $\cK^\perp=\cU\oplus \cV$ (Peirce decomposition) with
\begin{equation}\label{eq:Peirce}
\begin{split}
\cU&=\{x\in\cC: e_1 x=x=x e_2,\ e_2 x=0=x e_1\}=e_1\cC e_2,\\
\cV&=\{x\in\cC: e_2 x=x=x e_1,\ e_1 x=0=x e_2\}=e_2\cC e_1.
\end{split}
\end{equation}

For any $u\in\cU$, $\qup(u)=\qup(e_1 u)=\qup(e_1)\qup(u)=0$, so $\cU$, and $\cV$ too, are totally 
isotropic subspaces of $\cK^\perp$ paired by the norm. In particular, 
$\dim_\FF\cU=\dim_\FF\cV$, and this common value is either $0$, $1$ or $3$, 
depending on $\dim_\FF\cC$ being $2$, $4$ or $8$. The case of $\dim_\FF\cU=0$ is trivial, and the case of 
$\dim_\FF\cU=1$ is quite easy (and subsumed in the arguments below). Hence, let us assume that $\cC$ is a 
Cayley algebra (dimension $8$), so $\dim_\FF\cU=\dim_\FF\cV=3$.

For any $u_1,u_2\in \cU$ and $v\in\cV$, using \eqref{eq:qxy_linear} and \eqref{eq:q_adjoints} we get
\begin{gather*}
\bqup(u_1 u_2,\cK)\subseteq \bqup(u_1,\cK u_2)\subseteq \bqup(\cU,\cU)=0,\\
\bqup(u_1 u_2,v)=\bqup(u_1 u_2,e_2 v)=-\bqup(e_2 u_2,u_1 v)+
 \bqup(u_1,e_2)\bqup(u_2,v)=0.
 \end{gather*}
Hence $\cU^{2}$ is orthogonal to both $\cK$ and $\cV$, so it must be contained in $\cV$. Also 
$\cV^{2}\subseteq \cU$.

Besides,
\[
\bqup(\cU,\cU\cV)\subseteq \bqup(\cU^{2},\cV)\subseteq \bqup(\cV,\cV)=0=\bqup(\cV,\cU\cV),
\]
so that $\cU\cV\subseteq (\cU+\cV)^\perp=\cK$, and also $\cV\cU\subseteq \cK$. 
But for any $u\in\cU$ and $v\in \cV$, we have
\[
\bqup(u v,e_2)=-\bqup(u,e_2 v)=-\bqup(u,v),\quad
\bqup(u v,e_1)=-\bqup(u,e_1 v)=0,
\]
and the analogues for $v u$. We conclude that
\begin{equation}\label{eq:uv_vu}
u v=-\bqup(u,v)e_1,\quad v u=-\bqup(v,u)e_2.
\end{equation}

Now, for linearly independent elements $u_1,u_2\in\cU$, let $v\in\cV$ with $\bqup(u_1,v)\neq 0=\bqup(u_2,v)$.
 Then the alternative law gives $(u_1 u_2) v=-(u_1 v) u_2+u_1 (u_2 v+v u_2)=-\bqup(u_1,v)u_2\neq 0$, 
 so that $u_1 u_2\neq 0$. In particular $\cU^{2}\neq 0$, and the same happens with $\cV$.

Consider the trilinear map:
\begin{equation}\label{eq:trilinear}
\begin{split}
\cU\times\cU\times\cU&\longrightarrow \FF\\
(x,y,z)\ &\mapsto \bqup(x y,z).
\end{split}
\end{equation}
This is  alternating because $x^{2}=0$ for any $x\in \cU$ by the Cayley-Hamilton 
equation \eqref{eq:CayleyHamilton}, and $\bqup(x y,y)=-\bqup(x,y y)=0$ for any $x,y\in \cU$ 
by \eqref{eq:q_adjoints}. It is also nonzero, because $\cU^{2}\subseteq \cV$, so that 
$\bqup(\cU^{2},\cU)=\bqup(\cU^{2},\cC)\neq 0$.

Fix any basis $\{u_1,u_2,u_3\}$ of $\cU$ with $\bqup(u_1 u_2,u_3)=1$, and take 
$v_1\bydef u_2 u_3$, $v_2\bydef u_3 u_1$, $v_3\bydef u_1 u_2$. Then $\{v_1,v_2,v_3\}$ is the dual basis in 
$\cV$ relative to the norm, and the multiplication of the basis $\{e_1,e_2,u_1,u_2,u_3,v_1,v_2,v_3\}$ is 
completely determined. For instance, 
$v_1 v_2=v_1 (u_3 u_1)=-u_3 (v_1 u_1)=-u_3\bigl(-\bqup(v_1,u_1)e_2)=u_3$, ...

The multiplication table is given in Table \ref{ta:splitCayley}.

\begin{table}[ht!]\label{ta:C}
\[ \vbox{\offinterlineskip
\halign{\hfil$#$\enspace\hfil&#\vreglon
 &\hfil\enspace$#$\enspace\hfil
 &\hfil\enspace$#$\enspace\hfil&#\vregleta
 &\hfil\enspace$#$\enspace\hfil
 &\hfil\enspace$#$\enspace\hfil
 &\hfil\enspace$#$\enspace\hfil&#\vregleta
 &\hfil\enspace$#$\enspace\hfil
 &\hfil\enspace$#$\enspace\hfil
 &\hfil\enspace$#$\enspace\hfil&#\vreglon\cr
 &\omit\hfil\vrule width 1pt depth 4pt height 10pt
   &e_1&e_2&\omit&u_1&u_2&u_3&\omit&v_1&v_2&v_3&\omit\cr
 \noalign{\hreglon}
 e_1&&e_1&0&&u_1&u_2&u_3&&0&0&0&\cr
 e_2&&0&e_2&&0&0&0&&v_1&v_2&v_3&\cr
 &\multispan{11}{\hregletafill}\cr
 u_1&&0&u_1&&0&v_3&-v_2&&-e_1&0&0&\cr
 u_2&&0&u_2&&-v_3&0&v_1&&0&-e_1&0&\cr
 u_3&&0&u_3&&v_2&-v_1&0&&0&0&-e_1&\cr
 &\multispan{11}{\hregletafill}\cr
 v_1&&v_1&0&&-e_2&0&0&&0&u_3&-u_2&\cr
 v_2&&v_2&0&&0&-e_2&0&&-u_3&0&u_1&\cr
 v_3&&v_3&0&&0&0&-e_2&&u_2&-u_1&0&\cr
 &\multispan{12}{\hreglonfill}\cr}}
\]
\caption{Multiplication table of the split Cayley algebra}\label{ta:splitCayley}
\end{table}

The Cayley algebra with this multiplication table is called the \emph{split Cayley algebra} and 
denoted by $\cC_s(\FF)$.
The subalgebra spanned by $e_1,e_2,u_1,v_1$ is isomorphic to the algebra $\Mat_2(\FF)$ of $2\times 2$ matrices.

A basis like this will be said to be a \emph{canonical basis}.

\bigskip

This paper is devoted to studying the order two automorphisms in Cayley algebras. 

The situation is well-known in characteristic not $2$.
If $\tau$ is an order $2$ automorphism of a Cayley algebra $\cC$ over a field $\FF$ of characteristic not $2$,
Jacobson \cite{Jac58} proved that $\tau$ acts as the identity on a quaternion subalgebra $\cQ$ of $\cC$, and
as minus the identity on the orthogonal subspace $\cQ^\perp$ relative to the norm. Moreover, two
automorphisms of order $2$ are conjugate in the group of automorphisms of $\cC$ if and only if their 
subalgebras of fixed elements: $\Fix(\tau)=\{x\in \cC\mid \tau(x)=x\}$, are isomorphic. 
This is a consequence of the Cayley-Dickson doubling process.

In particular, this means that the split real Cayley algebra has two conjugacy classes of order $2$ automorphisms,
corresponding to the two isomorphism classes of quaternions algebras: $\Mat_2(\RR)$ and the classical
division quaternion algebra of Hamilton $\HH$. On the other hand, the real division Cayley algebra
has a unique conjugacy class of order $2$ automorphisms.

\smallskip

But the situation changes drastically over fields of characteristic $2$, and the goal of this paper is to classify
the conjugacy classes of order two automorphisms of Cayley algebras in this situation. To begin with,
it will be shown in Theorem \ref{th:alg_closed} that there are two types of order $2$ automorphisms. 

The automorphisms of
the  first type, that appear only in the split Cayley algebra, have a fixed subalgebra of dimension $6$. These fixed
subalgebras are the direct sum of a split quaternion subalgebra (i.e., a subalgebra isomorphic to $\Mat_2(\FF)$),
and a two-dimensional nilpotent radical.

On the other hand, the subalgebras of fixed elements of the automorphisms of the second type are twisted
forms of the group algebra of Klein's $4$-group $V_4$, the product of two copies of the cyclic group of order $2$. 
That is, after extending scalars to the algebraic closure, this subalgebra becomes isomorphic to the group
algebra $\FF V_4$.

\smallskip

As a side note, the automorphisms of order $3$ of Cayley algebras have been determined in \cite{Order3},
in connection with the study of idempotents of the so called symmetric composition algebras.

\bigskip

The paper is structured as follows. Section \ref{se:closed} is devoted to proving that there are two types
of order $2$ automorphisms over fields of characteristic $2$. More explicitly, there are two conjugacy classes
of order $2$ automorphisms over algebraically closed fields (Theorem \ref{th:alg_closed}), and these are 
described explicitly. They are determined by the dimension of the subalgebra of fixed elements, which may
be $4$ or $6$. Over arbitrary fields of characteristic $2$, the latter case is only present in the split
Cayley algebra.

Section \ref{se:twisted} deals with the twisted forms of the group algebra $\FF V_4$, which
are characterized in Lemma \ref{le:sigma}, and the extension to these algebras of the nonorthogonal
Cayley-Dickson doubling process originally considered in \cite{GP} only for purely inseparable field extensions
of exponent $1$.

With all this previous work done, the most difficult case of order $2$ automorphisms with four-dimensional
subalgebra of fixed elements is tackled in Section \ref{se:4}. The conjugacy classes of such automorphisms
are in bijection with isomorphism classes of pairs $(\cS,\sigma)$, for a subalgebra $\cS$ which is a 
twisted form $\FF V_4$, and a suitable linear form on it (Corollary \ref{co:conjugacy}). 

It turns out that the unique Cayley algebra, up to isomorphism, over any perfect field of characteristic $2$ has
precisely two conjugacy classes of order $2$ automorphisms, exactly as over algebraically closed fields, while
any Cayley algebra over a nonperfect field of characteristic $2$ has infinitely many conjugacy classes of order
$2$ automorphisms (Examples \ref{ex:split_conjugacy} and \ref{ex:division}).

\bigskip

\section{Algebraically closed fields}\label{se:closed}

The aim of this section is to prove that there are two types of order $2$ automorphisms of Cayley algebras 
over fields of characteristic $2$. These
are distinguished by the dimension of the subalgebra of fixed elements. Since this dimension is invariant under scalar
field extensions, we may work over algebraically closed fields, where it will be proved that there are 
exactly two conjugacy classes of order $2$ automorphisms.

\begin{lemma}\label{le:FixIm}
Let $\tau$ be an order $2$ automorphism of a Cayley algebra $\cC$ over a field $\FF$ of characteristic $2$ with 
norm $\qup$ and associated polar form $\bqup$.
Then the image of the endomorphism $\tau-\id$ coincides with the radical of the restriction of $\bqup$ to 
$\Fix(\tau)$.
\end{lemma}
\begin{proof}
As $\tau^2=\id\neq \tau$, and the characteristic is $2$, the endomorphism $\tau-\id$ is nilpotent of degree $2$:
$(\tau-\id)^2=0$, and hence we have
\[
0\neq \im (\tau-\id)\subseteq \Fix(\tau)=\ker(\tau-\id).
\]
Equation \eqref{eq:CayleyHamilton} implies that any automorphism is an isometry of $\qup$. Now, for 
any $a\in \Fix(\tau)$ and $b\in \cC$, we get
\[
\bqup\bigl(a,\tau(b)-b\bigr)=\bqup\bigl(\tau(a),\tau(b)\bigr)-\bqup\bigl(a,b)=0,
\]
and this gives $\bqup\bigl(\Fix(\tau),\im(\tau-\id)\bigr)=0$. Thus, $\im(\tau-\id)$ is contained in 
$\Fix(\tau)^\perp$ (the orthogonal subspace of $\Fix(\tau)$ relative to $\bqup$), and they are equal because 
they both have the same dimension $8-\dim\Fix(\tau)$. Therefore, we have 
$\im(\id-\tau)=\Fix(\tau)^\perp\subseteq \Fix(\tau)$ and the result follows.
\end{proof}

Our next result shows that over an algebraically closed field of characteristic $2$, there are exactly 
two conjugacy classes of order $2$ automorphisms. Recall that over an algebraically closed field of characteristic not
$2$ there is a unique conjugacy class of such automorphisms.

\begin{theorem}\label{th:alg_closed}
Let $\cC$ be the Cayley algebra over an algebraically closed field of characteristic $2$. Then the group of
automorphisms of $\cC$ contains
two conjugacy classes of order $2$ automorphisms.

More precisely, if $\tau$ is an order $2$ automorphism of $\cC$, then either
\begin{itemize}
\item 
$\dim\Fix(\tau)=6$ and there is a canonical basis (see Table \ref{ta:splitCayley}) such that
\begin{align*}
\tau(e_1)&=e_1, & \tau(e_2)&=e_2, & \tau(u_1)&=u_1, & \tau(v_1)&=v_1,\\
\tau(u_2)&=u_2+u_3, & \tau(u_3)&=u_3, & \tau(v_2)&=v_2, & \tau(v_3)&= v_2+v_3.
\end{align*}
\item
$\dim\Fix(\tau)=4$ and there is a canonical basis such that $\tau(e_1)=e_2$, $\tau(u_i)=v_i$, $i=1,2,3$.
\end{itemize}
\end{theorem}
\begin{proof}
If $\im(\tau-\id)$ is properly contained in $\Fix(\tau)=\ker(\tau-\id)$, the dimension of $\Fix(\tau)$ is at least
$5$, so it cannot be totally isotropic for $\bqup$. Thus there 
are elements $x,y\in\Fix(\tau)$ such that $\bqup(x,y)=1$. But $\bqup(x,y)=\bqup(1,\overline{x}y)$
by \eqref{eq:q_adjoints}. The element
$a=\overline{x}y$ also belongs to $\Fix(\tau)$, and hence $\Fix(\tau)$ contains the two-dimensional
composition subalgebra $\cK=\FF 1\oplus\FF a$ (note that $\bqup(1,1)=2\qup(1)=0$). Since the field is
algebraically closed, $\cK$ is isomorphic to $\FF\times\FF$, and hence $\Fix(\tau)$ contains two nonzero orthogonal
idempotents $e_1,e_2=1-e_1$: $e_1^2=e_1$, $e_2^2=e_2$, $e_1e_2=0=e_2e_1$. 

Consider the Peirce components in \eqref{eq:Peirce}: $\cU=e_1\cC e_2$, $\cV=e_2\cC e_1$, which are
invariant under $\tau$ because so are $e_1$ and $e_2$. Note that $\cU$ generates $\cC$, so it cannot
be contained in $\Fix(\tau)$, and the same applies to $\cV$. Therefore, $\tau-\id$ has two different Jordan
blocks in $\cU$, so there is a basis $\{u_1,u_2,u_3\}$ in $\cU$ with $\tau(u_1)=u_1$, $\tau(u_2)=u_2+u_3$,
and $\tau(u_3)=u_3$. Moreover, we can scale $u_1$ so as to get $\bqup(u_1u_2,u_3)=1$. As explained in
Section \ref{se:intro}, with $v_1=u_2u_3$, $v_2=u_3u_1$, and $v_3=u_1u_2$, the family
$\{e_1,e_2,u_1,u_2,u_3,v_1,v_2,v_3\}$ is a canonical basis of $\cC$ and 
$\tau(v_1)=\tau(u_2)\tau(u_3)=(u_2+u_3)u_3=v_1$, $\tau(v_2)=\tau(u_3)\tau(u_1)=u_3u_1=v_2$, and
$\tau(v_3)=\tau(u_1)\tau(u_2)=u_1(u_2+u_3)=v_3-v_2=v_3+v_2$, giving the first possibility.

\smallskip

We are left with the case $\Fix(\tau)=\im(\tau-\id)$. Lemma \ref{le:FixIm} shows that in this case $\Fix(\tau)$
is a $4$-dimensional (unital) subalgebra of $\cC$ and $\bqup$ is trivial in $\Fix(\tau)$, so that $\Fix(\tau)$ is
a maximal totally isotropic subspace of $\cC$ for $\bqup$. Let $a\in\cC$ be an element such that $\tau(a)-a=1$.
Since $\bqup$ is alternating, because the characteristic is $2$, we get
\begin{multline*}
1=\qup(1)=\qup\bigl(\tau(a)-a\bigr)=\qup\bigl(\tau(a)\bigr)+\qup(a)+\bqup\bigl(\tau(a),a\bigr)\\
  =\bqup\bigl(\tau(a),a\bigr)=\bqup\bigl(\tau(a)-a,a\bigr)=\bqup(1,a).
\end{multline*}
Then, as in the previous case, $\cK=\FF 1\oplus\FF a$ is a composition subalgebra of $\cC$ invariant under $\tau$, 
and $\tau(a)=1+a=\overline{a}$, so the restriction of $\tau$ to $\cK$ is the canonical involution. As before,
there are nonzero orthogonal idempotents $e_1,e_2=1-e_1$ such that $\cK=\FF e_1\oplus\FF e_2$, and 
$\tau(e_1)=\overline{e_1}=e_2$, so that $\tau$ swaps the two idempotents.

Consider again the Peirce components $\cU=e_1\cC e_2$, $\cV=e_2\cC e_1$, and note that $\tau(\cU)=\cV$ in
this case. The bilinear form $\bqup$ induces a nondegenerate bilinear map $\cU\times\cV\rightarrow \FF$,
and hence there is a nondegenerate bilinear form $\cU\times\cU\rightarrow\FF$ given by 
$(x,y)\mapsto\bqup\bigl(x,\tau(y)\bigr)$. Note that this is symmetric, because 
\[
\bqup\bigl(x,\tau(y)\bigr)=\bqup\bigl(\tau(x),\tau^2(y)\bigr)=\bqup\bigl(\tau(x),y\bigr)=\bqup\bigl(y,\tau(x)\bigr)
\]
for all $x,y\in\cU$. The dimension of $\cU$ being $3$, this nondegenerate symmetric bilinear form cannot be
alternating, and hence it is diagonalizable (see, e.g., \cite[Proposition 1.17]{EKM}), and since $\FF$
is algebraically closed, we can pick a basis $\{u_1,u_2,u_3\}$ of $\cU$, such that 
$\bqup\bigl(u_i,\tau(u_j)\bigr)$ is $1$ for $i=j$ and $0$ otherwise. Write $v_i=\tau(u_i)$, $i=1,2,3$. 

Note that \eqref{eq:qxy_linear} gives $\bqup(u_1u_2,u_1)=\qup(u_1)\bqup(u_2,1)=0=\bqup(u_1u_2,u_2)$.
Hence $u_1u_2$ is an element of $\cV$ orthogonal to $u_1$ and $u_2$, so there is an element $\alpha\in\FF$
such that $u_1u_2=\alpha v_3$ and $\bqup(u_1u_2,u_3)=\alpha\bqup(v_3,u_3)=\alpha$ 
(recall \eqref{eq:uv_vu}). 
Applying $\tau$, we get $v_1v_2=\alpha u_3$.
Apply again \eqref{eq:qxy_linear} to obtain
\[
\alpha^2=\bqup(u_1u_2,v_1v_2)=\bqup(v_1u_2,u_1v_2)+\bqup(u_1,v_1)\bqup(u_2,v_2)=1,
\]
because $u_1v_2=-\bqup(u_1,v_2)e_1=0$ by \eqref{eq:uv_vu}. Thus $\alpha=1$ and $u_1u_2=v_3$. In the
same vein we have $u_2u_3=v_1$ and $u_3u_1=v_2$, so the basis $\{e_1,e_2,u_1,u_2,u_3,v_1,v_2,v_3\}$
is a canonical basis, and this finishes the proof.
\end{proof}

\begin{remark}\label{re:6_4}
Let $\cC$ be the split Cayley algebra over a field of characteristic $2$, and let $\tau$ be one
of the two automorphisms that appear in Theorem \ref{th:alg_closed}, which can be defined over arbitrary fields,
once a canonical basis is chosen.
\begin{itemize}
\item
In the first case, $\dim\Fix(\tau)=6$ and $\Fix(\tau)$ contains its two-dimensional ideal $\cI=\FF u_3+\FF v_2$,
which coincides with $\im(\tau-\id)$, is the radical of the restriction of $\bqup$ to $\Fix(\tau)$, and satisfies 
$\cI^2=0$. This ideal is
supplemented by the subalgebra $\FF e_1\oplus\FF e_2\oplus\FF u_1\oplus\FF v_1$, which is the split
quaternion algebra, that is, it is isomorphic to $\Mat_2(\FF)$.
\item
In the second case, $\dim\Fix(\tau)=4$ and $\Fix(\tau)$ is a maximal totally isotropic subspace for $\bqup$.
Moreover, $\Fix(\tau)$ is isomorphic to the group algebra $\FF V_4$ of Klein's $4$-group, because
$\Fix(\tau)=\FF 1\oplus\FF(u_1+v_1)\oplus\FF (u_2+v_2)\oplus\FF(u_3+v_3)$, with $(u_i+v_i)^2=1$ for
$i=1,2,3$, and $(u_1+v_1)(u_2+v_2)=(u_2+v_2)(u_1+v_1)=u_3+v_3$, and cyclically. The nilpotent radical
of the commutative associative algebra $\Fix(\tau)$ is 
$\{x\in\Fix(\tau)\mid \qup(x)=0\}=\bigoplus_{i=1}^3\FF (1+u_i+v_i)$.
\end{itemize}
\end{remark}

The dimension of the fixed subalgebra of an automorphism does not change after extending scalars, and hence, 
over arbitrary fields of characteristic $2$, order $2$ automorphisms $\tau$ necessarily come in two flavors,
depending on whether $\dim\Fix(\tau)=6$ or $\dim\Fix(\tau)=4$. The last result of this section shows that
order $2$ automorphisms with $\dim\Fix(\tau)=6$ exist only
for the split Cayley algebra.

\begin{corollary}
Let $\cC$ be a Cayley algebra over a field $\FF$ of characteristic $2$, and let $\tau$ be an order $2$ automorphism
of $\cC$ with $\dim\Fix(\tau)=6$. Then $\cC$ is the split Cayley algebra and, moreover, such $\tau$ is
unique up to conjugation.
\end{corollary}
\begin{proof}
Theorem \ref{th:alg_closed} and Remark \ref{re:6_4} show that over an arbitrary field of characteristic $2$, 
if $\tau$ is an order $2$ automorphism with $\dim\Fix(\tau)=6$, then the radical $\cI$ of the restriction of $\bqup$
to $\Fix(\tau)$ is a two-dimensional ideal of $\Fix(\tau)$ with $\cI^2=0$. In particular, $\qup$ is trivial on
$\cI$, so it represents $0$ and this forces $\cC$ to be split.

The first lines of the proof of Theorem \ref{th:alg_closed} apply for arbitrary fields and show that there is
a two-dimensional composition subalgebra $\cK$ contained in $\Fix(\tau)$. Hence 
$\Fix(\tau)=\cK\oplus\bigl(\cK^\perp\cap\Fix(\tau)\bigr)$ (where, as usual, $\cK^\perp$ is the orthogonal subspace
relative to $\bqup$), and the radical of the restriction of $\bqup$ to 
$\cK^\perp\cap\Fix(\tau)$ equals $\cI$. Hence there are elements $u\in\cK^\perp\cap\Fix(\tau)$ with 
$\qup(u)\neq 0$. Pick one such element. Then $\cQ=\cK\oplus\cK u$ is a quaternion subalgebra contained
in $\Fix(\tau)$. If $\cQ$ were a division algebra, then $\qup$ would not represent $0$ in $\cQ^\perp$,
because $\cQ^\perp=\cQ v$ for any $v\in\cQ^\perp$ with $\qup(v)\neq 0)$, but
$\cI$ is contained in $\cQ^\perp$. Therefore, $\cQ$ is the split quaternion algebra (isomorphic to 
$\Mat_2(\FF)$) and therefore it contains nonzero orthogonal idempotents $e_1,e_2=1-e_1$. From this point on,
the proof in Theorem \ref{th:alg_closed} works over arbitrary fields.
\end{proof}

The remaining case: $\dim\Fix(\tau)=4$, over arbitrary fields of characteristic $2$, must wait until 
Section \ref{se:4}.

\bigskip

\section{Twisted forms of the group algebra of Klein's 
\texorpdfstring{$4$}{4}-group and the nonorthogonal Cayley-Dickson
doubling process}\label{se:twisted}

Remark \ref{re:6_4} shows that the $4$-dimensional subalgebras of fixed elements of order $2$ automorphisms
of Cayley algebras are twisted forms of the group algebra of Klein's $4$-group: $\FF V_4$. This section is devoted to
characterizing these twisted forms. These include the purely inseparable field extensions of 
degree $4$ and exponent $1$ of the ground field, and \cite[\S 4]{GP} describes a 
\emph{nonorthogonal Cayley-Dickson doubling process} from these fields. For Cayley algebras, this notion
will be extended here for all twisted form of $\FF V_4$.

\emph{Throughout this section, the ground field $\FF$ will be assumed to be of characteristic $2$.}

\begin{lemma}\label{le:sigma}
Let $\cS$ be a unital associative, commutative, $4$-dimensional algebra over $\FF$. Then $\cS$ is a twisted form
of $\FF V_4$ (i.e., $\cS\otimes_\FF \overline{\FF}$ is isomorphic to the group algebra $\overline{\FF} V_4$,
where $\overline{\FF}$ is an algebraic closure of $\FF$) if, and only if, it satisfies the following two conditions:
\begin{romanenumerate}
\item $x^2\in \FF 1$ for all $x\in \cS$,
\item there exists a linear map $\sigma\colon\cS\rightarrow \FF$, with $\sigma(1)=1$, such that the
(symmetric) bilinear form $(x,y)\mapsto \sigma(xy)$ is nondegenerate.
\end{romanenumerate}

Moreover, if these conditions are satisfied, there is an orthogonal basis $\{1,x_1,x_2,$ $x_1x_2\}$, relative
to the bilinear form $\sigma(xy)$, such that $x_1^2,x_2^2\in \FF^\times 1$.
\end{lemma}

\begin{proof}
If $\cS$ is a twisted form of $\FF V_4$, it is clear that $x^2\in\FF 1$ for all $x\in \cS$, as this is what happens 
in $\overline{\FF} V_4$. Define $\qup\colon\cS\rightarrow \FF$ by means of $x^2=\qup(x)1$ for all $x\in\cS$.
From $(x+y)^2=x^2+y^2$ for all $x,y$ by commutativity, it follows that $\qup$ is additive. It also satisfies
$\qup(\alpha x)=\alpha^2\qup(x)$ for all $\alpha\in\FF$, $x\in\cS$. Hence $\qup\colon \cS\rightarrow\FF$ is a 
semilinear map relative to the Frobenius endomorphism $\alpha\mapsto \alpha^2$ and, thus, 
$K\bydef \qup(\cS)$ is a subfield of $\FF$ containing $\FF^2$ and the degree $[K:\FF^2]$ is either $1$, $2$,
or $4$. Note that $K/\FF^2$ is a purely inseparable field extension of exponent $1$.

If $[K:\FF^2]=4$, then $\qup$ is one-to-one and $\cS$ is a purely inseparable field extension of degree $4$ and exponent $1$. In particular, there is a basis $\{1,x_1,x_2,x_1x_2\}$,  such that $x_1^2,x_2^2\in \FF^\times 1$.
Define the linear map $\sigma\colon\cS\rightarrow \FF$ with $\sigma(1)=1$ and 
$\sigma(x_1)=\sigma(x_2)=\sigma(x_1x_2)=0$. Then this basis is orthogonal relative to the bilinear
form $\sigma(xy)$, which is nondegenerate on $\cS$.

If $[K:\FF^2]=2$, there is an element $x_1\in\cS\setminus \FF 1$ such that $x_1^2=\alpha 1$, with 
$\alpha\in\FF\setminus\FF^2$, such that $\qup(\cS)=\FF^2 1\oplus \FF^2 \alpha$. Take now 
$y\in\cS\setminus(\FF 1\oplus\FF x_1)$. Then $y^2=(\mu^2+\nu^2\alpha)1$ for some $\mu,\nu\in\FF$. Changing 
$y$ by $y+1$ if needed, we may assume $\mu\neq 0$.
Take now $x_2=\mu^{-1}(y+\nu x_1)$, so that 
$\qup(x_2)=\mu^{-2}(\mu^2+\nu^2\alpha+\nu^2\alpha)=1$, and $\{1,x_1,x_2,x_1x_2\}$ is an $\FF$-basis
of $\cS$ with $x_1^2,x_2^2\in\FF^\times 1$ and we may define $\sigma\colon\cS\rightarrow \FF$ as above.

Finally, if $[K:\FF]=1$, that is, $K=\FF^2$, then $\cS=\FF 1\oplus N$, with $N=\{x\in \cS\mid x^2=0\}=\ker \qup$
being the nilpotent radical of $\cS$. Note that $N^2\neq 0$, because the square of the nilpotent radical of $\FF V_4$ 
is not $0$. Hence, there are elements $x,y\in N$ with $xy\neq 0$. Then $\{x,y,xy\}$ is a basis of $N$, and
with $x_1=1+x$, $x_2=1+y$, we obtain the basis $\{1,x_1,x_2,x_1x_2=1+x+y+xy\}$ with $x_1^2=x_2^2=1$,
and again, we define the linear map $\sigma\colon\cS\rightarrow \FF$ by $\sigma(1)=1$, 
$\sigma(x_1)=\sigma(x_2)=\sigma(x_1x_2)=0$.

\smallskip

Conversely, assume conditions (i) and (ii) are satisfied. Then there is an orthogonal basis $\{1,x_1,x_2,x_3\}$
of $\cS$ relative to the nondegenerate symmetric bilinear form $\sigma(xy)$ (see, e.g., \cite[\S 1.1]{EKM})
Let $x_1^2=\alpha 1$, $x_2^2=\beta x_2$, so that $\alpha=\sigma(x_1^2)\neq 0$, 
$\beta=\sigma(x_2^2)\neq 0$. 
Then $\sigma(x_1x_2)=\sigma(x_1)=\sigma(x_2)=\sigma(x_3)=0$, as $1,x_1,x_2,x_3$ are orthogonal relative to 
$\sigma(xy)$. Thus $\ker\sigma=\FF x_1\oplus\FF x_2\oplus\FF x_3$. But 
$\sigma(x_1(x_1x_2))=\sigma(x_1^2x_2)=\alpha\sigma(x_2)=0$, so $x_1x_2$ is orthogonal to $x_1$. It is also
orthogonal to $x_2$ and to $1$, so it belongs to $\FF x_3$. Besides, $x_1(x_1x_2)=\alpha x_2\neq 0$, so
$x_1x_2\neq 0$. Hence $\{1,x_1,x_2,x_1x_2\}$ is also an orthogonal basis, relative to $\sigma$. We conclude
that $\cS$ is isomorphic to the quotient $\FF[X,Y]/(X^2-\alpha,Y^2-\beta)$, which is a twisted form of
$\FF[X,Y]/(X^2-1,Y^2-1)\cong \FF V_4$.
\end{proof}

\begin{corollary}\label{co:perfect}
If $\FF$ is a perfect field, the only twisted form of $\FF V_4$ is, up to isomorphism,  $\FF V_4$.
\end{corollary}

\begin{remark}\label{re:perfect}
If $\FF$ is a perfect field, the only Cayley algebra over $\FF$ is, up to isomorphism, the split one. This is
because the only quaternion algebra over $\FF$ is, up to isomorphism, the split one, as any quaternion
algebra is isomorphic to an algebra of the form $\CD(\cK,\mu)=\cK\oplus\cK u$ for a two-dimensional separable
algebra and a nonzero scalar $\mu$. Since $\FF$ is perfect, $\mu=\alpha^2$ for some $\alpha\in\FF$, and
the element $\alpha 1+u$ is isotropic: $\qup(\alpha 1+u)=\alpha^2+\mu=0$.
\end{remark}

Note that if $\cC$ is a Cayley algebra with norm $\qup$ and $\cS$ is a  subalgebra of $\cC$ which is
a twisted form of $\FF V_4$, then it is necessarily a unital subalgebra, as otherwise the unity $e$ of the
subalgebra would be a proper idempotent $e$ of $\cC$ and, by \eqref{eq:CayleyHamilton}, we would have 
$\bqup(e,1)=1$ and $\qup(e)=0$, so there would be a canonical basis with $e=e_1$ and the centralizer of $e$ 
(that is, the subspace of elements $x\in\cC$ with $ex=xe$) would be $\FF e_1\oplus\FF e_2$ (see the multiplication
in Table \ref{ta:C}), a contradiction with $\cS$ being commutative. 

Now,
condition (i) in Lemma \ref{le:sigma} and \eqref{eq:CayleyHamilton} show
 that $x^2=\qup(x)1$ for all $x\in\cS$
and that $\qup$ is additive on $\cS$. This implies that $\bqup$ is trivial on $\cS$. In particular $\overline{x}=x$
for any $x\in\cS$.

Let $\sigma\colon\cS\rightarrow \FF$ be a linear map as in condition (ii) of Lemma \ref{le:sigma} (this is not 
unique!) The nondegeneracy of $\bqup$ gives an element $\ell\in\cC$ such that 
\[
\bqup(\ell,x)=\sigma(x)
\]
for all $x\in\cS$. In particular, $1=\sigma(1)=\bqup(\ell,1)$, so $\overline{\ell}=1+\ell$ and $\cK=\FF 1+\FF\ell$
is a two-dimensional composition subalgebra of $\cC$. Let $\mu=\qup(\ell)\,(\in\FF)$,

For any $x,y\in\cS$, \eqref{eq:q_adjoints} gives
\[
\bqup(x,y\ell)=\bqup(\overline{y}x,\ell)=\bqup(yx,\ell)=\sigma(yx)=\sigma(xy).
\]
and hence, as $\sigma(xy)$ is nondegenerate, $\bqup$ induces a nondegenerate pairing 
$\cS\times\cS\ell\rightarrow\FF$. We conclude that $\dim\cS\ell=4$. Besides, if $x\in\cS\cap\cS\ell$, then
$x=y\ell$ for some $y\in\cS$ and for all $z\in\cS$ we have
\[
\sigma(xz)=\bqup(x,z\ell)=\bqup(y\ell,z\ell)=\bqup(y,z)\qup(\ell)=0,
\]
because $\bqup$ is trivial on $\cS$. By the nondegeneracy of $\sigma(xy)$, this forces $x=0$. We conclude
that $\cC$ is the direct sum:
\[
\cC=\cS\oplus\cS\ell.
\]
By repeated use of \eqref{eq:yxxbar} and its linearization, we get for $u,v\in\cS$:
\[
\begin{split}
(v\ell)u&=(v\ell)\overline{u}=(vu)\overline{\ell}+\bqup(\ell,u)v\\
  &=\bigl(\sigma(u)v+uv\bigr)+(uv)\ell.\quad\text{($\cS$ is commutative and $\overline{\ell}=1+\ell$.)}
\end{split}
\]
In particular, 
\begin{equation}\label{eq:ul}
\ell u=\bigl(\sigma(u)1+u\bigr)+u\ell.
\end{equation}
We also get
\[
\begin{split}
u(v\ell)&=u(\ell v)+\sigma(v)u+uv\quad\text{(because of \eqref{eq:ul})}\\
  &=\sigma(v)u+uv+\overline{u}(\ell v)\\
  &=\sigma(v)u+uv+\bqup(u,\ell)v+\overline{\ell}(uv)\\
  &=\sigma(u)v+\sigma(v)u+\ell(uv)\quad\text{(because $\overline{\ell}=1+\ell$)}\\
  &=\bigl(\sigma(uv)1+\sigma(u)v+\sigma(v)u+uv\bigr)+(uv)\ell\quad\text{(again by \eqref{eq:ul}),}
\end{split}
\]
and
\[
\begin{split}
(u\ell)(v\ell)&=\bigl(u(v\ell)\bigr)\ell+u\Bigl(\ell(v\ell)+(v\ell)\ell\Bigr)\quad\text{(by alternativity)}\\
  &=\bigl(u(v\ell)\bigr)\ell + \bqup(\ell,1)u(v\ell)+\bqup(v\ell,1)u\ell+\bqup(\ell,v\ell)u
           \quad\text{(using \eqref{eq:CayleyHamilton})}\\
  &=\Bigl(\bigl(\sigma(uv)1+\sigma(u)v+\sigma(v)u+uv\bigr)+(uv)\ell\Bigr)\ell\\
  &\qquad\qquad + \bigl(\sigma(uv)1+\sigma(u)v+\sigma(v)u+uv\bigr)+(uv)\ell\\
  &\qquad\qquad +\sigma(v)u\ell\quad\text{(using $\bqup(v\ell,1)=\bqup(\ell,v)=\sigma(v)$}\\
  &\hspace*{150pt}\text{and
         $\bqup(\ell,v\ell)=\qup(\ell)\bqup(v,1)=0$)}\\
  &=\bigl(\sigma(uv)1+\sigma(u)v+\sigma(v)u+(1+\mu)uv\bigr)\\
  &\qquad\qquad\qquad\qquad +\bigl(\sigma(uv)1+\sigma(u)v+uv\bigr)\ell\quad \text{(as $\ell^2=\ell+\mu 1$).}
\end{split}
\]

Therefore, the multiplication on $\cC=\cS\oplus\cS\ell$ is determined by the multiplication in $\cS$ and by the
conditions
\begin{equation}\label{eq:CDtwisted}
\begin{split}
(v\ell)u&=\bigl(\sigma(u)v+uv\bigr)+(uv)\ell,\\
u(v\ell)&=\bigl(\sigma(uv)1+\sigma(u)v+\sigma(v)u+uv\bigr)+(uv)\ell,\\
(u\ell)(v\ell)&=\bigl(\sigma(uv)1+\sigma(u)v+\sigma(v)u+(1+\mu)uv\bigr)\\
 &\qquad\qquad\qquad\qquad\qquad +\bigl(\sigma(uv)1+\sigma(u)v+uv\bigr)\ell,
\end{split}
\end{equation}
for $u,v\in\cS$, while the quadratic form is given by
\begin{equation}\label{eq:CDtwisted_q}
\begin{split}
\qup(u+v\ell)&=\qup(u)+\mu\qup(v)+\bqup(u,v\ell)\\
  &=\qup(u)+\mu\qup(v)+\sigma(uv),
\end{split}
\end{equation}
where $\qup(x)$ is determined by $x^2=\qup(x)1$ for all $x\in\cS$.

\begin{remark}\label{re:twisted_CD}
Under the conditions above, the subspace $\cK=\FF 1+\FF\ell$ is a composition subalgebra of $\cC$, and if
$\{1,x_1,x_2,x_1x_2\}$ is an orthogonal basis of $\cS$ relative to $\sigma(xy)$, with $x_1^2=\alpha$,
$x_2^2=\beta$, then $\cQ=\cK\oplus\cK x_1=\CD(\cK,\alpha)$ is a quaternion subalgebra of $\cC$, while
$\cC=\cQ\oplus\cQ x_2=\CD(\cQ,\beta)$.
\end{remark}

\begin{example}\label{ex:split_all}
Let $\cC$ be the split Cayley algebra with canonical basis $\{e_1,e_2,u_1,u_2,$ $u_3,v_1,v_2,v_3\}$. Then
$\cS=\FF 1\oplus \bigl(\oplus_{i=1}^3\FF(u_i+v_i)\bigr)$ is isomorphic to the group algebra $\FF V_4$ (see Remark
\ref{re:6_4}). The basis $\{1,u_1+v_1,u_2+v_2,u_3+v_3\}$ is orthogonal relative to the bilinear form
$\sigma(xy)$, where $\sigma(1)=1$, $\sigma(u_i+v_i)=0$, $i=1,2,3$. Besides, $\ell=e_1\not\in\cS$, satisfies
$\bqup(\ell,x)=\sigma(x)$ for all $x\in\cS$, and hence $\cC=\cS\oplus \cS\ell$.
\end{example}

The setting is ready to extend the nonorthogonal Cayley-Dickson doubling process defined in \cite[\S 4]{GP}.

\begin{definition}\label{df:twistedCD}
Let $\cS$ be a twisted form of the group algebra $\FF V_4$, let $\qup\colon\cS\rightarrow \FF$ be defined by
$x^2=\qup(x)1$ for all $x\in \cS$. Let $\sigma\colon\cS\rightarrow\FF$ be a linear map with $\sigma(1)=1$ and
such that the bilinear form $\sigma(xy)$ is nondegenerate (see Lemma \ref{le:sigma}), and let $\mu\in\FF$.

The algebra $\Cay(\cS,\sigma,\mu)$ is defined as the formal direct sum of two copies of $\cS$, one of them
labeled by a symbol $\ell$: 
\[
\Cay(\cS,\sigma,\mu)=\cS\oplus\cS\ell, 
\]
with multiplication given by imposing that
$\cS$ is a subalgebra and by equations \eqref{eq:CDtwisted}. 

Then $\Cay(\cS,\sigma,\mu)$ is called the \emph{nonorthogonal Cayley-Dickson double of $(\cS,\sigma)$ with
parameter $\mu$}.
\end{definition}

This doubling process provides indeed Cayley algebras:

\begin{theorem}
Let $\cS$ be a twisted form of the group algebra $\FF V_4$, let $\qup\colon\cS\rightarrow \FF$ be defined by
$x^2=\qup(x)1$ for all $x\in \cS$. Let $\sigma\colon\cS\rightarrow\FF$ be a linear map with $\sigma(1)=1$ and
such that the bilinear form $\sigma(xy)$ is nondegenerate, and let $\mu\in\FF$. Then 
$\Cay(\cS,\sigma,\mu)$ is a Cayley algebra with norm given by \eqref{eq:CDtwisted_q}: 
$\qup(u+v\ell)=\qup(u)+\mu\qup(v)+\sigma(uv)$ for all $u,v\in\cS$.
\end{theorem}

\begin{proof} 
The proof can be done by straightforward lengthy computations. Alternatively, it is enough to prove that, if
$\overline{\FF}$ denotes an algebraic closure of $\FF$, then $\Cay(\cS,\sigma,\mu)\otimes_\FF\overline{\FF}$ is
the Cayley algebra over $\overline{\FF}$, so the field $\FF$ can be assumed to be algebraically closed. In this
case, an orthogonal basis $\{1,x_1,x_2,x_3=x_1x_2\}$ of $\cS$ relative to $\sigma$ can be taken with 
$x_1^2=1=x_2^2$. Consider the roots $\alpha,\beta$ in $\FF$ of the polynomial $X^2+X+\mu$ and a
canonical basis of the Cayley algebra $\cC$. Then the
element $\hat\ell=\alpha e_1+\beta e_2$ of $\cC$ satisfies $\qup(\hat\ell)=\alpha\beta=\mu$ and
$\bqup(\hat\ell,1)=\alpha+\beta=1$. 
The arguments previous to Remark \ref{re:twisted_CD} show that
$\cC=\hat\cS\oplus\hat\cS\hat\ell$, where 
$\hat\cS=\FF 1\oplus \bigl(\oplus_{i=1}^3\FF(u_i+v_i)\bigr)$ is isomorphic
to the group algebra $\FF V_4$, and the linear map $\cS\rightarrow \hat\cS$, $x_i\mapsto u_i+v_i$, $i=1,2,3$,
extends to an isomorphism $\Cay(\cS,\sigma,\mu)\rightarrow \cC$ with $\ell\mapsto \hat\ell$.
\end{proof}

It is quite easy to get order $2$ automorphisms of the algebras $\Cay(\cS,\sigma,\mu)$.

\begin{proposition}\label{pr:CDt_order2}
Let $\cS$ be a twisted form of the group algebra $\FF V_4$, let $\qup\colon\cS\rightarrow \FF$ be defined by
$x^2=\qup(x)1$ for all $x\in \cS$. Let $\sigma\colon\cS\rightarrow\FF$ be a linear map with $\sigma(1)=1$ and
such that the bilinear form $\sigma(xy)$ is nondegenerate, and let $\mu\in\FF$. Then the linear
automorphism of $\Cay(\cS,\sigma,\mu)$ given by
\[
u+v\ell\mapsto u+v(1+\ell)=(u+v)+v\ell
\]
for all $u,v\in \cS$, is an order $2$ automorphism of $\Cay(\cS,\sigma,\mu)$, and its subalgebra of fixed elements
is exactly $\cS$.
\end{proposition}
\begin{proof}
The element $1+\ell$ is the conjugate of $\ell$ under the canonical involution of $\Cay(\cS,\sigma,\mu)$, 
because $\bqup(\ell,1)=\qup(1+\ell)-\qup(1)-\qup(\ell)
=\bigl(\qup(1)+\mu+\sigma(1)\bigr)-\qup(1)-\mu=\sigma(1)=1$. In
particular $\qup(1+\ell)=\qup(\ell)=\mu$. Besides, for all $u\in\cS$, $\sigma(u)=\bqup(u,\ell)=\bqup(u,1+\ell)$.
Thus the same formulas \eqref{eq:CDtwisted} that work for
$\cS$, $\sigma$ and $\ell$ work for $\cS$, $\sigma$, and $1+\ell$, and the result follows.
\end{proof}

Let us finish this section with a characterization of the subalgebras of a Cayley algebra that are twisted forms
of the group algebra $\FF V_4$.

\begin{proposition}\label{pr:characterization}
Let $\cS$ be a unital subalgebra of a Cayley algebra $\cC$. Then $\cS$ is a twisted form of the group
algebra $\FF V_4$ if and only if $\cS$ is a maximal totally isotropic subspace for the alternating form $\bqup$.
\end{proposition}
\begin{proof}
The arguments after Remark \ref{re:perfect} show that if $\cS$ is a twisted form of $\FF V_4$, then $\bqup$
is trivial on $\cS$. Since the dimension of $\cS$ is $4$, it follows that $\cS$ is a maximal totally isotropic
subspace for $\bqup$.

For the converse, we may extend scalars and assume that the ground field $\FF$ is algebraically closed. Then
$\cS=\FF 1\oplus\cX$ with $\cX=\{x\in\cS\mid \qup(x)=0\}$, which is an ideal of $\cS$. 
Since $\bqup$ is nondegenerate, we may pick up
an element $a\in\cC$ such that $\bqup(a,1)=1$ and $\bqup(a,\cX)=0$. The subalgebra $\cK=\FF 1+\FF a$ is
a separable subalgebra of $\cC$, so that it is isomorphic to $\FF\times\FF$ because $\FF$ is algebraically closed.
Thus $\cK=\FF e_1\oplus\FF e_2$ for orthogonal idempotents $e_1$ and $e_2$.
Using \eqref{eq:q_adjoints} we get
\[
\begin{split}
\bqup(e_1\cX,\cX)&=\bqup(e_1,\cX^2)\subseteq \bqup(e_1,\cX)=0,\\
\bqup(e_1\cX,\cK)&=\bqup(\cX,e_2\cK)\subseteq\bqup(\cX,\cK)=0,
\end{split}
\]
and we conclude that $e_1\cX$ is contained in $(\cK+\cX)^\perp=\cX$ and, therefore, 
$\cX=(\cX\cap\cU)\oplus (\cX\cap\cV)$, where $\cU$ and $\cV$ are given in \eqref{eq:Peirce}. Both $\cU$ and
$\cV$ generate $\cC$, so they cannot be equal to $\cX$. Without loss of generality, we may assume that
the dimension of $\cX\cap\cU$ is $2$, and hence we may take a basis $\{u_1,u_2,u_3\}$ of $\cU$ such
that $\cX\cap\cU=\FF u_1+\FF u_2$ and $\bqup(u_1u_2,u_3)=1$. Then, with $v_1=u_2u_3$, $v_2=u_3u_1$,
and $v_3=u_1u_2$, $\{e_1,e_2,u_1,u_2,u_3,v_1,v_2,v_3\}$ is a canonical basis of $\cC$. Moreover, we have
$\cX=\FF u_1+\FF u_2+\FF v_3$, as $v_3=u_1u_2\in\cX$, and hence $\cS=\FF 1+\FF u_1+\FF u_2+\FF v_3$
is generated by $x=1+u_1$ and $y=1+u_2$, that satisfy $x^2=1=y^2$ and $xy=yx$, so that
$\cS$ is, up to isomorphism, the group algebra $\FF V_4$.
 \end{proof}

\bigskip

\section{Order \texorpdfstring{$2$}{2} automorphisms with \texorpdfstring{$4$}{4}-dimensional 
fixed subalgebra}\label{se:4}

Let $\cC$ be a Cayley algebra over a field $\FF$ of characteristic $2$ with norm $\qup$, 
and let $\tau$ be an order $2$ 
automorphism of $\cC$ with $\dim_\FF\Fix(\tau)=4$. Theorem \ref{th:alg_closed} and Remark \ref{re:6_4}
show that $\Fix(\tau)$ is a twisted form of $\FF V_4$ and $\bqup$ is trivial on $\Fix(\tau)$. Moreover,
$\Fix(\tau)=\im(\tau-\id)$ so, in particular, there is an element $\ell\in\cC$ such that $\tau(\ell)-\ell=1$.
Consider the linear form $\sigma\colon\Fix(\tau)\rightarrow \FF$, given by $\sigma(x)=\bqup(\ell,x)$ for
all $x\in\Fix(\tau)$.

\begin{lemma}\label{le:tau_sigma}
Under the conditions above, $\sigma$ does not depend on the element $\ell$ satisfying $\tau(\ell)=1+\ell$, 
and the bilinear form $\sigma(xy)$ on $\Fix(\tau)$ is nondegenerate.
\end{lemma}

\begin{proof}
If $\ell'$ is another element with $\tau(\ell')=1+\ell'$, then $\ell+\ell'\in\Fix(\tau)$. Since $\bqup$ is trivial 
on $\Fix(\tau)$ it follows that $\sigma(x)=\bqup(\ell,x)=\bqup(\ell',x)$ for all $x\in\Fix(\tau)$.

Now, if $x\in\Fix(\tau)$ satisfies $x\ell=0$, then $0=\tau(x\ell)=\tau(x)\tau(\ell)=x(1+\ell)=x+0=x$. As a 
consequence, $\dim_\FF\Fix(\tau)\ell=4$. Moreover, for $x\in \Fix(\tau)\cap\Fix(\tau)\ell$, $x=y\ell$ for some
$y\in\Fix(\tau)$, and $y\ell=x=\tau(x)=\tau(y)\tau(\ell)=y(1+\ell)$, so $y=0=x$. Therefore we
have the decomposition $\cC=\Fix(\tau)\oplus\Fix(\tau)\ell$ and then, since $\bqup$ is trivial on both
$\Fix(\tau)$ and $\Fix(\tau)\ell$ (remember \eqref{eq:qxy_linear}), it produces a nondegenerate pairing
$\Fix(\tau)\times\Fix(\tau)\ell\rightarrow \FF$. But for all $x,y\in\Fix(\tau)$ we have
\[
\sigma(xy)=\bqup(\ell,xy)=\bqup(\overline{x}\ell,y)=\bqup(x\ell,y),
\]
and hence $\sigma(xy)$ is nondegenerate.
\end{proof}

Because of Lemma \ref{le:tau_sigma}, we will write $\sigma_\tau$ for the linear map on $\Fix(\tau)$ above,
as it depends only on $\tau$ and not on the element $\ell$.

The next result solves the conjugation problem for order $2$ automorphisms with fixed subalgebras of dimension
$4$.

\begin{theorem}\label{th:conjugacy}
Let $\tau$ and $\tau'$ be two order $2$ automorphisms of a Cayley algebra $\cC$ over a field of characteristic
$2$ with $\dim_\FF\Fix(\tau)=4=\dim_\FF\Fix(\tau')$. Then $\tau$ and $\tau'$ are conjugate in the group
of automorphisms of $\cC$ if and only if the pairs $\bigl(\Fix(\tau),\sigma_\tau\bigr)$ and 
$\bigl(\Fix(\tau'),\sigma_{\tau'}\bigr)$ are isomorphic,
that is, if there exists an isomorphism $\Psi\colon\Fix(\tau)\rightarrow \Fix(\tau')$ such that 
$\sigma_\tau=\sigma_{\tau'}\circ\Psi$.
\end{theorem}

\begin{proof}
If $\tau$ and $\tau'$ are conjugate, there is an isomorphism $\Psi\in\Aut(\cC)$ such that 
$\tau'=\Psi\circ\tau\circ\Psi^{-1}$. Then the restriction of $\Psi$ to $\Fix(\tau)$ gives an isomorphism
$\Fix(\tau)\rightarrow \Fix(\tau')$. Besides, if $\tau(\ell)=1+\ell$, and $\ell'=\Psi(\ell)$, then $\tau'(\ell')=1+\ell'$,
and for all $x\in\Fix(\tau)$, we have
\[
\sigma_\tau(x)=\bqup(\ell,x)=\bqup\bigl(\Psi(\ell),\Psi(x)\bigr)=\bqup\bigl(\ell',\Psi(x)\bigr)
=\sigma_{\tau'}\bigl(\Psi(x)\bigr).
\]

Conversely, if $\Psi\colon\Fix(\tau)\rightarrow \Fix(\tau')$ is an algebra isomorphism satisfying 
$\sigma_\tau=\sigma_{\tau'}\circ\Psi$, then by Witt's Extension Theorem (see, e.g., \cite[Theorem 8.3]{EKM}),
$\Psi$ extends to an isometry $\hat\Psi$ of $(\cC,\qup)$. Let $\ell,\ell'\in\cC$ with $\tau(\ell)=1+\ell$ and
$\tau'(\ell')=1+\ell'$, and let $\hat\ell=\hat\Psi(\ell)$. Note that $\ell$ and $\hat\ell$ have the same norm. 
Then, for all $x\in\Fix(\tau)$ we have
\[
\bqup\bigl(\hat\ell,\Psi(x)\bigr)=\bqup\bigl(\hat\Psi(\ell),\hat\Psi(x)\bigr)=\bqup(\ell,x)=\sigma_\tau(x),
\]
so we get, for all $y\in \Fix(\tau')$
\[
\bqup(\ell',y)=\sigma_{\tau'}(y)=\sigma_\tau\circ\Psi^{-1}(y)
=\bqup\bigl(\hat\ell,\Psi\circ\Psi^{-1}(y)\bigr)=\bqup(\hat\ell,y),
\]
and this proves $\hat\ell-\ell'\in\Fix(\tau')^\perp=\Fix(\tau')$, which implies 
\[
\tau'(\hat\ell)=\tau'(\ell'+\hat\ell-\ell')=1+\ell'+\hat\ell-\ell'=1+\hat\ell.
\]
Then, the algebra isomorphism $\Psi\colon \Fix(\tau)\rightarrow \Fix(\tau')$ extends to an automorphism,
also denoted by $\Psi$, of the whole $\cC$, as follows:
\[
\begin{split}
\cC=\Fix(\tau)\oplus\Fix(\tau)\ell&\longrightarrow \cC=\Fix(\tau')\oplus\Fix(\tau')\hat\ell,\\
 u+v\ell\quad &\mapsto\quad \Psi(u)+\Psi(v)\hat\ell
\end{split}
\]
that satisfies $\tau'=\Psi\circ\tau\circ\Psi^{-1}$.
\end{proof}

\begin{corollary}[of the proof]\label{co:isomorphisms_extend}
Let $\cC$ be a Cayley algebra over a field $\FF$ of characteristic $2$, and let $\cS$ and $\cS'$ be two subalgebras
of $\cC$ that are twisted forms of $\FF V_4$. Then any isomorphism $\cS\rightarrow\cS'$ extends to an
automorphism of $\cC$.
\end{corollary}

\begin{corollary}\label{co:conjugacy}
Let $\cC$ be a Cayley algebra over a field $\FF$ of characteristic $2$. Then the assignment 
\[
[\tau]\mapsto [(\Fix(\tau),\sigma_\tau)]
\]
is a bijection between the set of conjugacy classes of order $2$ automorphisms of $\cC$ with $4$-dimensional
subalgebras of fixed elements, and the set of isomorphism classes of pairs $(\cS,\sigma)$, where
$\cS$ is a subalgebra of $\cC$, which is a twisted form of the group algebra $\FF V_4$, and 
$\sigma\colon\cS\rightarrow \FF$ is a linear form
such that $\sigma(1)=1$ and the bilinear form $\sigma(xy)$ is nondegenerate.
\end{corollary}

\begin{example}\label{ex:split_conjugacy}
Let $(\cS,\sigma)$ be any pair consisting of a twisted form of $\FF V_4$ and a linear form 
$\sigma\colon\cS\rightarrow \FF$
such that $\sigma(1)=1$ and the bilinear form $\sigma(xy)$ is nondegenerate.

Then $\Cay(\cS,\sigma,0)=\cS\oplus\cS\ell$ is the split Cayley algebra because, by construction (Definition 
\ref{df:twistedCD}), $\ell$ has trivial norm. Therefore, the split Cayley algebra contains isomorphic copies
of all the twisted forms of $\FF V_4$. (This reminds us of the fact that the split Cayley algebra contains
isomorphic copies of all the quaternion algebras over the ground field.)

In particular, if $K/\FF$ is a purely inseparable field extension of degree $4$ and exponent $1$, then 
any linear form $\sigma\colon K\rightarrow \FF$ with $\sigma(1)=1$ satisfies that $\sigma(xy)$ is nondegenerate,
as $\sigma(x^2)\neq 0$ for all $x\neq 0$. Moreover, the only automorphism of $K$ is the identity. Hence we
have an infinite family of pairs $(K,\sigma)$, with $\sigma$ varying over the linear forms $K\rightarrow \FF$
with $\sigma(1)=1$, and two such pairs $(K,\sigma)$ and $(K,\sigma')$ are isomorphic if and only if 
$\sigma=\sigma'$. As a consequence, we get an infinite family of nonconjugate order $2$ automorphisms of
the split Cayley algebra. Note that, in this case, the field $\FF$ is not perfect.

At the other extreme case, if $\FF$ is perfect (and hence the only Cayley algebra, up to isomorphism, is the split one
--see Remark \ref{re:perfect}), the only twisted form of $\FF V_4$ is, up to isomorphism,
$\FF V_4$ itself (Corollary \ref{co:perfect}). 
Moreover, given any linear form $\sigma\colon\FF V_4\rightarrow \FF$ with $\sigma(1)=1$
and $\sigma(xy)$ nondegenerate, there is an orthogonal basis $\{1,x_1,x_2,x_3=x_1x_2\}$ with 
$x_1^2=1=x_2^2$. Then any two such pairs $(\FF V_4,\sigma)$ and $(\FF V_4,\sigma')$ are isomorphic.
As a consequence, over a perfect field, the unique Cayley algebra $\cC$ has exactly two conjugacy classes
of order $2$ automorphisms, one with $\dim_\FF\Fix(\tau)=6$ and the other with $\dim_\FF\Fix(\tau)=4$.
\end{example}

\begin{example}\label{ex:division}
If $\cC$ is a division Cayley algebra over a field $\FF$ of characteristic $2$, then any unital commutative
subalgebra of $\cC$ is necessarily a field, and hence any subalgebra which is a twisted form of
$\FF V_4$ is a purely inseparable field extension of $\FF$ of degree $4$ and exponent $1$.

In this case, $\cC$ is obtained by iterating twice the Cayley-Dickson doubling process starting with a separable
field extension $\cK$ of $\FF$ of degree $2$, so $\cC=(\cK\oplus\cK u)\oplus (\cK\oplus\cK u)v$,
for nonzero elements $u,v$, such that $\bqup(u,\cK)=0$, $\bqup(v,\cK\oplus\cK u)=0$. Then
$\FF 1\oplus\FF u\oplus\FF v\oplus \FF(uv)$ is a commutative subalgebra of $\cC$, and hence a purely
inseparable field extension of $\FF$ of degree $4$ and exponent $1$. The previous example shows us
that $\cC$ has an infinite family of nonconjugate order $2$ automorphisms.
\end{example}


\end{document}